\documentclass[11pt,reqno]{amsart}
\usepackage{amsmath,amssymb,amsthm,mathrsfs}
\usepackage{xcolor}
\usepackage[authoryear,round,sort]{natbib}
\usepackage[hidelinks]{hyperref}
\usepackage{enumitem}
\usepackage[a4paper,textwidth=154mm,textheight=225mm,centering]{geometry}
\allowdisplaybreaks
\numberwithin{equation}{section}
\newtheorem{theorem}{Theorem}[section]
\newtheorem{lemma}{Lemma}[section]
\newtheorem{proposition}{Proposition}[section]
\newtheorem{corollary}{Corollary}[section]
\theoremstyle{definition}

\theoremstyle{remark}

\newcommand{\R}{\mathbb R}
\newcommand{\E}{\mathbb E}
\newcommand{\Pbb}{\mathbb P}

\newcommand{\Sslow}{\mathfrak S_X}

\title[Exact asymptotics and fractal properties of GFBM]
{Exact asymptotics and fractal properties of
generalized fractional Brownian motion}

\author[Y. Li]{Yumeng Li}
\address{Yumeng Li, School of Statistics and Mathematics,
Zhongnan University of Economics and Law,
Wuhan, Hubei 430073, China}
\email{li-yu-meng@163.com}

\author[M. Tong]{Mengxin Tong}
\address{Mengxin Tong, School of Mathematics and Statistics, Wuhan University, Wuhan 430072, China}
\email{mengxintong@whu.edu.cn}
\author[R. Wang]{Ran Wang}
\address{Ran Wang, School of Mathematics and Statistics, Wuhan University, Wuhan 430072, China}
\email{rwang@whu.edu.cn}
\date{}
\begin{document}

\begin{abstract}
 
Let $X=\{X(t)\}_{t\ge0}$ be a generalized fractional Brownian motion
with the representation
$$\displaystyle
X(t)=\int_{\mathbb R}
\bigl((t-u)_+^\alpha-(-u)_+^\alpha\bigr)
|u|^{-\gamma/2}\,B(du),\qquad t\ge0,
$$ 
where $B$ is a Gaussian random measure with Lebesgue control measure,
$\gamma\in(0,1)$, and
$\alpha\in(-1/2+\gamma/2,\,1/2)$.
We decompose $X$ as the sum of a weighted
fractional Brownian motion with Hurst index $\alpha+1/2$ and a Gaussian process with
continuously differentiable paths on $(0,\infty)$.
This decomposition yields exact small-ball asymptotics and identifies
the constants in laws of the iterated logarithm, uniform moduli
of continuity and non-differentiability.   We also relate extremal oscillations to fractal dimensions, determine the Hausdorff spectra of fast and slow points, and identify an exact Hausdorff measure for the graph away from the origin.

\end{abstract}

\maketitle
\enlargethispage{2pt}

\section{Introduction}
The generalized fractional Brownian motion (GFBM) introduced by \citet{PT2019} is a centered Gaussian process with the representation
\begin{equation}\label{eq:GFBM-def}
X(t):=\int_{\R}\bigl((t-u)_+^\alpha-(-u)_+^\alpha\bigr)
                  |u|^{-\gamma/2}\,B(du),\qquad t\geq0,
\end{equation}
where $B$ is a Gaussian random measure with Lebesgue control measure and
\begin{equation*}
\gamma\in(0,1),\qquad
\alpha\in\left(-\frac12+\frac\gamma2,\frac12+\frac\gamma2\right).
\end{equation*}
The process is self-similar with index
$$
H:=\alpha-\frac\gamma2+\frac12\in(0,1).
$$
If $\gamma=0$, then $X$ is  a fractional Brownian motion (fBm) up to a constant.

GFBM arises as a scaling limit of power-law shot noise processes with
nonstationary  amplitudes \citep{PT2019}. The parameter
$\gamma$ makes it possible to model such nonstationarity within a
self-similar framework. \citet{IPT2022}
characterized the semimartingale properties of GFBM, with applications to asset pricing. 

\citet{IPT2021} proved that, when $\alpha\leq1/2$, the sample paths
are almost surely locally $(H-\varepsilon)$-H\"older continuous
for every $0<\varepsilon<H$. When $\alpha<1/2$,
\citet{WX2022a} established exact uniform moduli of continuity,
small-ball estimates, and local laws of the iterated logarithm
(LILs).  They subsequently obtained integral
criteria for lower functions and Chung's LILs at zero and infinity
\citep{WX2022b}. For fractional integrals
of GFBM, \citet{LWW2026} established integral criteria for their
lower classes at zero and infinity and derived the corresponding
Chung's LILs.

Throughout this paper, we assume that
\begin{equation}\label{eq:working-range}
\gamma\in(0,1),\qquad
-\frac12+\frac\gamma2<\alpha<\frac12.
\end{equation}
Under these assumptions, we develop a simple approach based on
decomposing $X$ into a weighted fBm and a Gaussian remainder with
continuously differentiable paths on $(0,\infty)$.
This decomposition allows us to identify the exact oscillation
constants in terms of standard fBm constants and establish exact
logarithmic small-ball asymptotics. These results refine the local
regularity results of \citet{IPT2021}, sharpen the oscillation and
small-ball results of \citet{WX2022a}, and determine the common
optimal constant in Chung's LILs at zero and infinity studied by
\citet{WX2022b}. We also determine the Hausdorff dimension spectra
and hitting criteria for fast and slow points and identify an
exact Hausdorff measure for the graph away from the origin.
  
Using the same Gaussian random measure as in \eqref{eq:GFBM-def}, define
\begin{equation}\label{eq:FBM-def}
Y(t):=\int_{\R}\bigl((t-u)_+^\alpha-(-u)_+^\alpha\bigr)\,B(du).
\end{equation}
The Mandelbrot--Van Ness representation \citep{MV1968} shows that 
the normalized process $Y(t)/c_{1,1}$ is a standard fBm with Hurst index $\alpha+\frac12\in(0,1)$, where
\begin{equation*}
\begin{aligned}
c_{1,1}
&=\frac{\Gamma(\alpha+1)}
{\sqrt{\Gamma(2\alpha+2)\cos(\pi\alpha)}}.
\end{aligned}
\end{equation*}  
See
\citet[Theorem~1.3.1]{Mishura2008}.
That is,
\[
\E\left|\frac{Y(t)-Y(s)}{c_{1,1}}\right|^2=|t-s|^{2\alpha+1}.
\]

The following proposition is the main structural result of this paper.

\begin{proposition}\label{prop:smooth-coupling}
Assume that \eqref{eq:working-range} holds. Then
\begin{equation}\label{eq:smooth-decomposition}
X(t)=t^{-\gamma/2}Y(t)+Z(t),
\qquad t>0,
\end{equation} 
where $Z$ is a centered Gaussian process
with sample paths that are almost surely continuously differentiable
on $(0,\infty)$. Moreover, $Z$ extends continuously to $[0,\infty)$
with $Z(0)=0$.
\end{proposition}

Recall the
small-ball constant of standard fBm.
For each $\eta\in(0,1)$, let
$B^\eta=\{B^\eta(t):t\geq0\}$ be a standard fBm with
Hurst index $\eta$, normalized by $\E\left[B^\eta(1)^2\right]=1$.
We denote its small-ball constant by
\begin{equation}\label{eq:osc-small-ball}
\kappa_\eta:=
-\lim_{\varepsilon\downarrow0}
\varepsilon^{1/\eta}
\log\mathbb P\left\{
\sup_{0\leq t\leq1}|B^\eta(t)|
\le\varepsilon
\right\}
\in(0,\infty).
\end{equation}
The existence of this small-ball constant was established
in \citet{LiLinde1998} and \citet{Shao03}; see also
\citet[Theorem~6.9]{LiShao2001}.

The following theorem identifies the exact constants in the
pointwise and uniform oscillation laws of $X$ away from the origin.

\begin{theorem}\label{thm:exact-oscillations}
Assume that \eqref{eq:working-range} holds.
\begin{itemize}
    \item[(i)](Khinchin's LIL).
For every fixed $t>0$, almost surely,
\begin{equation}\label{eq:exact-local-khinchin}
\limsup_{r\downarrow0}\sup_{0\le h\le r}
\frac{|X(t+h)-X(t)|}
{r^{\alpha+1/2}\sqrt{2\log\log(1/r)}}
=c_{1,1} t^{-\gamma/2}.
\end{equation}

\noindent
\item[(ii)] (Chung's LIL).
For every fixed $t>0$, almost surely,
\begin{equation}\label{eq:exact-chung-lil}
\liminf_{r\downarrow0}\displaystyle
\sup_{0\le h\le r}
\frac{
|X(t+h)-X(t)|
}{
r^{\alpha+1/2}/(\log\log(1/r))^{\alpha+1/2
}}
=
c_{1,1} \kappa_{\alpha+1/2}^{\alpha+1/2}
t^{-\gamma/2}.
\end{equation}
 
\item[(iii)]  (Exact uniform modulus of continuity).
For every fixed $0<a<b<\infty$, almost surely,
\begin{equation}\label{eq:exact-uniform-modulus}
\lim_{r\downarrow0}
\sup_{a\le t\le b}
\sup_{0<h\le r}
\frac{|X(t+h)-X(t)|}
{h^{\alpha+1/2}\sqrt{2\log(1/h)}}
=\,c_{1,1} a^{-\gamma/2}.
\end{equation}

\item[(iv)]  (Cs\"org\H{o}--R\'ev\'esz modulus of non-differentiability).
For every fixed $0<a<b<\infty$, almost surely,
\begin{equation}\label{eq:exact-nondifferentiability}
\liminf_{r\downarrow0}
\frac{(\log(1/r))^{\alpha+1/2}}{r^{\alpha+1/2}}
\inf_{a\le t\le b}\sup_{0\leq h\leq r}|X(t+h)-X(t)|
=c_{1,1} \kappa_{\alpha+1/2}^{\alpha+1/2} b^{-\gamma/2}.
\end{equation}
\end{itemize}
\end{theorem}
Theorem~\ref{thm:exact-oscillations}\textup{(i)--(iii)}
identifies the exact constants in the oscillation results of
\citet[Theorems~1.1(a), 1.4(a), and 1.5(a)]{WX2022a}
in terms of the corresponding fBm constants.
Part~\textup{(iv)} extends the fBm modulus of non-differentiability
established by \citet{WX2019} to GFBM.

Our next theorem establishes exact logarithmic small-ball asymptotics,
sharpening the two-sided estimates of \citet[Theorem~1.2]{WX2022a}.

\begin{theorem}\label{thm:gfbm-small-ball}
Assume that \eqref{eq:working-range} holds.
Then, for every $r>0$,
\begin{equation}\label{eq:gfbm-small-ball-origin}
\lim_{\varepsilon\downarrow0}
\left(\frac{\varepsilon}{r^H}\right)^{\frac{1}{\alpha+1/2}}
\log\Pbb\left\{\sup_{0\leq t\leq r}|X(t)|\leq\varepsilon\right\}
=-c_{1,2},
\end{equation}
where
\begin{equation}\label{eq:gfbm-small-ball-constant}
c_{1,2}
:=H^{-1}(\alpha+1/2)\cdot\,c_{1,1}^{\frac{1}{\alpha+1/2}}\cdot \kappa_{\alpha+1/2}.
\end{equation}
\end{theorem}

By \citet[Remark~2.1]{WX2022b}, the small-ball asymptotics in
Theorem~\ref{thm:gfbm-small-ball} yield the following Chung's LILs
at zero and infinity.

\begin{corollary}\label{cor:gfbm-endpoint-chung} 
Assume that \eqref{eq:working-range} holds.
Then, almost surely,
\begin{equation}\label{eq:gfbm-chung-origin}
\liminf_{r\downarrow0}
\frac{(\log\log(1/r))^{\alpha+1/2}}{r^H}\,\sup_{0\leq t\leq r}|X(t)|
=c_{1,2}^{\alpha+1/2}
\end{equation}
and
\begin{equation}\label{eq:gfbm-chung-infinity}
\liminf_{r\to\infty}
\frac{(\log\log r)^{\alpha+1/2}}{r^H}\,\sup_{0\leq t\leq r}|X(t)|
=c_{1,2}^{\alpha+1/2}.
\end{equation}
\end{corollary}

 The decomposition \eqref{eq:smooth-decomposition} also relates extremal oscillations
over deterministic sets to their packing, Minkowski, and Hausdorff
dimensions; see Theorems~\ref{thm:fast-set-oscillations}
and~\ref{thm:main}. These comparisons yield the dimension spectra
and hitting probabilities of fast and slow points.

The rest of the paper is organized as follows.
In Section~\ref{sec:decomposition}, we establish the
smooth decomposition of GFBM and derive its consequences
for exact oscillation laws and small-ball asymptotics.
Section~\ref{sec:fractal-points} is devoted to the
fractal properties of fast and slow points and sample
paths. We study extremal oscillations over analytic sets
and compact sets. 
These results lead to the Hausdorff dimension spectra
and hitting criteria for fast and slow points.
We also establish an exact Hausdorff gauge for the
graph of GFBM away from the origin.

\section{Smooth decomposition and exact asymptotics}
\label{sec:decomposition}

\subsection{Smooth decomposition}\label{subsec:smooth-decomposition}
 
\begin{proof}[Proof of Proposition~\ref{prop:smooth-coupling}]
We adapt the arguments in
\citet[Lemma~3.6]{Khoshnevisan2014} and
\citet[Proposition~2.1]{WX2022a}. 

By \eqref{eq:GFBM-def} and \eqref{eq:FBM-def},
\begin{equation}\label{eq Z-integ}
Z(t)=\int_{\R}k(t,u)\,B(du),
\qquad t>0,
\end{equation}
where
\[
k(t,u):=
\left[(t-u)_+^\alpha-(-u)_+^\alpha\right]
\left(|u|^{-\gamma/2}-t^{-\gamma/2}\right).
\]
For $0<u<t$, the identity
\[
u^{-\gamma/2}-t^{-\gamma/2}
=\frac{\gamma}{2}(t-u)
\int_0^1[u+z(t-u)]^{-\gamma/2-1}\,dz
\]
gives
\[
k(t,u)=\frac{\gamma}{2}(t-u)^{\alpha+1}
\int_0^1[u+z(t-u)]^{-\gamma/2-1}\,dz.
\]
Since $\alpha>-1/2$, setting $k(u,u)=0$ shows that
$k(\cdot,u)$ is locally absolutely continuous on
$(0,\infty)$ for every $u>0$.
For every $u<0$, it is smooth on this interval.

We now consider the  process
\[
Z'(t):=\int_{\R}\partial_t k(t,u)\,B(du),
\qquad t>0.
\]
We shall show that this stochastic integral is well defined,
that $Z'$ admits a locally H\"older continuous modification,
and that it is indeed the pathwise derivative
of $Z$.

For $u\notin\{0,t\}$, direct differentiation yields
\[
\begin{aligned}
\partial_t k(t,u)
={}\alpha(t-u)_+^{\alpha-1}
\left(|u|^{-\gamma/2}-t^{-\gamma/2}\right)
+\frac{\gamma}{2}t^{-\gamma/2-1}
\left[(t-u)_+^\alpha-(-u)_+^\alpha\right].
\end{aligned}
\]
When $\alpha=0$, we   interpret the first
term as zero.

Fix $0<a<b<\infty$.
We first establish the estimates
\begin{equation}\label{eq:bound}
\sup_{t\in[a,b]}
\left(
\|k(t,\cdot)\|_{L^2(\R)}^2
+\|\partial_t k(t,\cdot)\|_{L^2(\R)}^2
\right)<\infty
\end{equation}
and
\begin{equation}\label{eq:kernel-increment}
\|\partial_t k(t,\cdot)-\partial_s k(s,\cdot)\|_{L^2(\R)}^2
\le c_{2,1}|t-s|^{2\alpha+1},
\qquad s,t\in[a,b].
\end{equation} 

We split the integrals at $u=a/2$.
For $u\le a/2$ and $t\in[a,b]$, we have $t-u\ge a/2$.
Direct differentiation and the mean value theorem give,
for almost every $u\le a/2$,
\[
|\partial_t k(t,u)|+|\partial_t^2 k(t,u)|
\le c_{2,2}
\begin{cases}
1+|u|^{-\gamma/2}+|u|^\alpha,
&-1\le u\le a/2,\\
|u|^{\alpha-1},
&u<-1.
\end{cases}
\]
The right-hand side is square-integrable over
$(-\infty,a/2]$, since $0<\gamma<1$ and
$-1/2<\alpha<1/2$.
The mean value theorem therefore yields
\begin{equation}\label{eq:coupling-g-far}
\int_{-\infty}^{a/2}
|\partial_t k(t,u)-\partial_s k(s,u)|^2\,du
\le c_{2,3}|t-s|^2,
\qquad s,t\in[a,b].
\end{equation}

For $u\in[a/2,b]\setminus\{t\}$ and $t\in[a,b]$,
we can write
\[
\partial_t k(t,u)
=\frac{\gamma}{2}(t-u)_+^\alpha A(t,u),
\]
where
\[
A(t,u):=
\alpha\int_0^1
[u+z(t-u)]^{-\gamma/2-1}\,dz
+t^{-\gamma/2-1}.
\]
Since
\[
u+z(t-u)\ge a/2,
\qquad
(t,u,z)\in[a,b]\times[a/2,b]\times[0,1],
\]
both $A$ and its derivative with respect to $t$
are uniformly bounded on $[a,b]\times[a/2,b]$.
Moreover, $\partial_t k(t,u)=0$ for $u>b$.
Consequently,
\begin{equation}\label{eq:coupling-g-near}
\begin{aligned}
&\int_{a/2}^{\infty}
|\partial_t k(t,u)-\partial_s k(s,u)|^2\,du\\
 \le &\,
c_{2,4}\int_{a/2}^{b}
|(t-u)_+^\alpha-(s-u)_+^\alpha|^2\,du
+c_{2,4}|t-s|^2
\int_{a/2}^{b}(s-u)_+^{2\alpha}\,du\\
 \le& \,
c_{2,5}\left(
|t-s|^{2\alpha+1}+|t-s|^2
\right).
\end{aligned}
\end{equation}
Here we used $2\alpha>-1$ and the identity
\[
\int_{\R}
|(t-u)_+^\alpha-(s-u)_+^\alpha|^2\,du
=c_{1,1}^2|t-s|^{2\alpha+1}.
\] 

Combining \eqref{eq:coupling-g-far} and
\eqref{eq:coupling-g-near}, and using $2\alpha+1<2$,
we obtain \eqref{eq:kernel-increment}.
The same pointwise bounds also imply
\[
\sup_{t\in[a,b]}
\|\partial_t k(t,\cdot)\|_{L^2(\R)}^2<\infty.
\]
Since $k(a,\cdot)\in L^2(\R)$, the local absolute
continuity of $k(\cdot,u)$ and Minkowski's inequality give
\[
\sup_{t\in[a,b]}\|k(t,\cdot)\|_{L^2(\R)}
\le
\|k(a,\cdot)\|_{L^2(\R)}
+\int_a^b\|\partial_r k(r,\cdot)\|_{L^2(\R)}\,dr
<\infty.
\]
This proves \eqref{eq:bound} and, in particular,
shows that $Z'$ is a well-defined centered Gaussian process.

By the Wiener isometry and \eqref{eq:kernel-increment},
\[
\E|Z'(t)-Z'(s)|^2
\le c_{2,1}|t-s|^{2\alpha+1},
\qquad s,t\in[a,b].
\]
Hence, for every $p\ge2$, Gaussian moment estimates yield
\[
\E|Z'(t)-Z'(s)|^p
\le C_p|t-s|^{p(\alpha+1/2)},
\qquad s,t\in[a,b].
\]
Taking $p$ arbitrarily large and applying Kolmogorov's
continuity theorem, we obtain a modification of $Z'$
whose sample paths are locally H\"older continuous
of every order $\delta\in(0,\alpha+1/2)$ on $(0,\infty)$.
We continue to denote this modification by $Z'$.

It remains to identify $Z'$ as the pathwise derivative of $Z$.
For each fixed $t>0$, \eqref{eq:bound} and the stochastic
Fubini theorem imply
\[
\begin{aligned}
\int_1^t Z'(r)\,dr
&=\int_{\R}
\left(\int_1^t\partial_r k(r,u)\,dr\right)B(du)\\
&=\int_{\R}[k(t,u)-k(1,u)]\,B(du)\\
&=Z(t)-Z(1),
\qquad\text{a.s.}
\end{aligned}
\]
Taking a countable intersection over positive rational $t$
and using the continuity of both sides, we obtain this
identity simultaneously for all $t>0$ on an event of
probability one.
Thus $Z$ has continuously differentiable sample paths
on $(0,\infty)$, with derivative $Z'$.

Finally, we show that $Z$ extends continuously to the origin.
Since $\alpha+1/2>\gamma/2$, choose
$\eta\in(\gamma/2,\alpha+1/2)$.
The $\eta$-H\"older continuity of $Y$ near zero,
together with $Y(0)=X(0)=0$ and the continuity of $X$
at zero, yields
\[
|Z(t)|
\le |X(t)|+t^{-\gamma/2}|Y(t)|
=|X(t)|+O(t^{\eta-\gamma/2})
\longrightarrow0
\qquad\text{a.s. as }t\downarrow0.
\]
Hence $Z$ extends continuously to $[0,\infty)$
with $Z(0)=0$.
\end{proof}

\subsection{Exact oscillation laws}\label{subsec:exact-oscillations}

 \begin{proof}[Proof of Theorem~\ref{thm:exact-oscillations}]
  We use the decomposition \eqref{eq:smooth-decomposition}
to derive the local oscillation properties of $X$
from the corresponding results for standard fBm.
More precisely, Proposition~\ref{prop:smooth-coupling}
and the continuity of $Y$ imply that, for every
$0<a<b<\infty$, almost surely,
\begin{equation}\label{eq:oscillation-transfer}
\sup_{t\in[a,b]}
\left|
X(t+h)-X(t)
-t^{-\gamma/2}\bigl(Y(t+h)-Y(t)\bigr)
\right|
\le c_{2,6}h,
\qquad 0<h\le1,
\end{equation}
where $c_{2,6}$ is a finite positive random constant. 

Since $\alpha+1/2<1$, the remainder in
\eqref{eq:oscillation-transfer} vanishes under each
of the normalizations in \textup{(i)--(iv)}.
The assertions therefore follow from the corresponding
oscillation results for fBm; see
\citet[Section~7]{LiShao2001},
\citet[Theorem~3.3]{MonradRootzen1995},
\citet{Talagrand1996}, and
\citet[Theorem~1.2]{WX2019}.
We give the details for \textup{(iii)} below;
the remaining cases follow by similar arguments.

The uniform modulus of continuity in
\citet[Eq.~(7.6)]{LiShao2001}, together with the stationary increments and self-similarity of $Y$, implies that, for every fixed nonempty compact
interval $I\subset(0,\infty)$,
\[
\lim_{r\downarrow0}
\sup_{t\in I}\sup_{0<h\le r}
\frac{|Y(t+h)-Y(t)|}
{h^{\alpha+1/2}\sqrt{2\log(1/h)}}
=c_{1,1}
\qquad\text{a.s.}
\]
Taking $I=[a,b]$, using
$t^{-\gamma/2}\le a^{-\gamma/2}$ on this interval,
and applying \eqref{eq:oscillation-transfer}, we obtain
\[
\lim_{r\downarrow0}
\sup_{t\in[a,b]}\sup_{0<h\le r}
\frac{|X(t+h)-X(t)|}
{h^{\alpha+1/2}\sqrt{2\log(1/h)}}
\le c_{1,1}a^{-\gamma/2}
\qquad\text{a.s.}
\]

For the matching lower bound, set
\[
\delta_n:=\frac{b-a}{n+1},
\qquad n\ge1.
\]
For each $n$, restrict the supremum over $t$ to
$[a,a+\delta_n]$, on which the weight is bounded below
by $(a+\delta_n)^{-\gamma/2}$.
Applying the preceding fBm limit on this interval
and using \eqref{eq:oscillation-transfer} gives
\[
\lim_{r\downarrow0}
\sup_{t\in[a,b]}\sup_{0<h\le r}
\frac{|X(t+h)-X(t)|}
{h^{\alpha+1/2}\sqrt{2\log(1/h)}}
\ge c_{1,1}(a+\delta_n)^{-\gamma/2}
\qquad\text{a.s.}
\]
Taking a countable intersection, we obtain an event
of probability one on which these inequalities hold
for all $n\ge1$.
Letting $n\to\infty$ yields the matching lower bound
$c_{1,1}a^{-\gamma/2}$ and completes the proof of
\textup{(iii)}.
\end{proof}

\subsection{Exact small-ball asymptotics}\label{sec:small-balls}
   
\begin{lemma}\label{lem:remainder-small-ball}
Assume that \eqref{eq:working-range} holds.
There exist constants $c_{2,7},c_{2,8}>0$
such that
\begin{equation}\label{eq:remainder-small-ball-bound}
\Pbb\left\{
\sup_{0\le t\le1}|Z(t)|\le\varepsilon
\right\}
\ge\exp\{-c_{2,7}/\varepsilon\},
\qquad 0<\varepsilon<c_{2,8}.
\end{equation}
\end{lemma}

\begin{proof} Recall \eqref{eq Z-integ}.
By the homogeneity of $k$ and
the Wiener isometry,
\[
\E|Z'(t)|^2
=t^{2H-2}
\int_{\R}|\partial_t k(1,u)|^2\,du,
\]
where the integral is finite by
\eqref{eq:bound}.
Minkowski's inequality therefore gives a constant
$c_{2,9}>0$ such that, for $0<s<t$,
\begin{equation}\label{dbound}
\begin{aligned}
d_{Z}(s,t)
:=\bigl(\E|Z(t)-Z(s)|^2\bigr)^{1/2}
\le\int_s^t\|Z'(u)\|_{L^2(\Omega)}\,du
\le c_{2,9}(t^H-s^H).
\end{aligned}
\end{equation}
The $H$-self-similarity of $Z$ implies that
\eqref{dbound} also holds for $s=0$.

For $0<\eta\le c_{2,9}$, set
\[
t_n:=\left({nc_{2,9}^{-1}\eta}\right)^{1/H},
\quad n\ge0.
\]
By \eqref{dbound},
\[
d_Z(t_{n-1},t_n)\leq\eta,\qquad n\geq1.
\]
Let $L_\eta$ be the largest integer $n$ such that $t_n\leq1$. Then, 
\[
N([0,1],d_Z,\eta)
\leq L_\eta+1
\leq 2L_\eta
\leq 2c_{2,9}\eta^{-1}.
\]
Here $N([0,1],d_Z,\eta)$ denotes
the smallest number of $d_Z$-balls
of radius $\eta$ needed to cover $[0,1]$. 
Applying \citet[Lemma~2.2]{Talagrand1995}
with $\psi(\eta)=2c_{2,9}{\eta}^{-1}$,
  we obtain that for all sufficiently
small $\varepsilon>0$,
\[
\Pbb\left\{
\sup_{s,t\in[0,1]}
|Z(t)-Z(s)|\le\varepsilon
\right\}
\ge\exp\{-c_{2,7}/\varepsilon\}.
\]
Since $Z(0)=0$, this proves
\eqref{eq:remainder-small-ball-bound}.
\end{proof}

\begin{proof}[Proof of Theorem~\ref{thm:gfbm-small-ball}]
Set
\[
\rho(s):=s^{-\gamma/2}
\mathbf{1}_{(0,1]}(s),
\qquad s>0.
\]
The upper essential regularization
\[
\rho^*(s):=
\lim_{\delta\downarrow0}
\operatorname*{ess\,sup}_{x>0,\ |x-s|<\delta}\rho(x)
\]
coincides with $\rho(s)$ for every $s>0$, as follows
directly from the definition. Moreover, since $H>0$,

\[
\begin{aligned}
\sum_{k=-\infty}^{\infty}
2^k
\|\rho^*\|_{L^\infty[2^k,2^{k+1}]}^{\frac{2}{2\alpha+1}}
&\leq
1+\sum_{k=-\infty}^{-1}
2^{\frac{2kH}{2\alpha+1}}<\infty.
\end{aligned}
\]
Thus, the weighted small-ball theorem of
\citet[Theorem~4.6 and the subsequent discussion of $q=\infty$
on p.~2072]{LifshitsLinde2005} applies to the standard fBm
$Y/c_{1,1}$ with Hurst index $\alpha+1/2$.
Consequently, 
\begin{equation}\label{eq:weighted-fbm-small-ball}
\begin{aligned}
\lim_{\varepsilon\downarrow0}
\varepsilon^{\frac{1}{\alpha+1/2}}
\log\Pbb\left\{
\sup_{0\le s\le1}
|s^{-\gamma/2}Y(s)|\le\varepsilon
\right\}
=\, -\kappa_{\alpha+1/2}
c_{1,1}^{\frac{1}{\alpha+1/2}}
\int_0^1s^{-\frac{\gamma}{2\alpha+1}}\,ds
=\,-c_{1,2}.
\end{aligned}
\end{equation}
Here and below, $s^{-\gamma/2}Y(s)$ is understood
to be zero at $s=0$, by continuous extension.

By Lemma~\ref{lem:remainder-small-ball},
for every $\delta>0$,
\[
\lim_{\varepsilon\downarrow0}
\varepsilon^{\frac{1}{\alpha+1/2}}
\log\Pbb\left\{
\sup_{0\leq s\leq1}|Z(s)|
\leq\delta\varepsilon\right\}=0.
\]
By the triangle inequality and the
Gaussian correlation inequality
\citep{Royen2014},
for every $\delta\in(0,1)$,
\[
\begin{aligned}
&\Pbb\left\{
\sup_{0\leq s\leq1}
|s^{-\gamma/2}Y(s)|
\leq(1-\delta)\varepsilon\right\}\times
\Pbb\left\{
\sup_{0\leq s\leq1}|Z(s)|
\leq\delta\varepsilon\right\}\\
 \leq &\,
\Pbb\left\{
\sup_{0\leq s\leq1}|X(s)|
\leq\varepsilon\right\}\\
 \leq &\,
\frac{
\Pbb\left\{
\sup_{0\leq s\leq1}
|s^{-\gamma/2}Y(s)|
\leq(1+\delta)\varepsilon\right\}
}{
\Pbb\left\{
\sup_{0\leq s\leq1}|Z(s)|
\leq\delta\varepsilon\right\}
}.
\end{aligned}
\]

Taking logarithms in the preceding inequalities and letting
$\varepsilon\downarrow0$ and then $\delta\downarrow0$, we obtain
\[
\lim_{\varepsilon\downarrow0}
\varepsilon^{\frac{1}{\alpha+1/2}}
\log\Pbb\left\{
\sup_{0\leq s\leq1}|X(s)|
\leq\varepsilon\right\}
=-c_{1,2}.
\]
The $H$-self-similarity of $X$ then yields
\eqref{eq:gfbm-small-ball-origin}. 
\end{proof}

\section{Fractal properties of sample paths} 
\label{sec:fractal-points}

\subsection{Fractal properties  of fast and slow points}
\label{subsec:fast-slow-points}

For $\theta>0$, define the sets of
$\theta$-fast and $\theta$-slow points by
\begin{equation}\label{eq:fast-set}
\mathfrak F_X(\theta):=
\left\{t>0:
\limsup_{h\downarrow0}
\frac{t^{\gamma/2}|X(t+h)-X(t)|}
{h^{\alpha+1/2}\sqrt{2\log(1/h)}}
\geq c_{1,1}\theta
\right\}
\end{equation}
and
\begin{equation}\label{eq:slow-set}
\Sslow(\theta):=
\left\{t>0:
\limsup_{h\downarrow0}
\frac{t^{\gamma/2}|X(t+h)-X(t)|}
{h^{\alpha+1/2}}
\leq c_{1,1}\theta
\right\}.
\end{equation}

 By Theorem~\ref{thm:exact-oscillations}\textup{(i)}
and Fubini's theorem, almost surely both
$\mathfrak F_X(\theta)$ and $\Sslow(\theta)$ have zero
Lebesgue measure for every $\theta>0$.
We investigate the Hausdorff dimension spectra and hitting
properties of these exceptional sets. In particular, we show
that both
$\bigcup_{\theta>0}\mathfrak F_X(\theta)$ and
$\bigcup_{\theta>0}\Sslow(\theta)$ have full
Hausdorff dimension almost surely.

We first consider fast points and extremal increments over
deterministic sets. For fBm, these questions were studied
by \citet{KS2000}, while
\citet[Theorem~5.3]{KPX2000} established exact oscillation
laws in terms of packing and Minkowski dimensions.
To formulate the corresponding results for $X$, we use
$\dim_H$ and $\dim_P$ to denote the Hausdorff and packing
dimensions, respectively, and
$\underline{\dim}_M$ and $\overline{\dim}_M$ to denote
the lower and upper Minkowski dimensions, respectively.
We refer to \citet{Mattila1995} and \citet{Falconer2014} for the  definitions.

The following theorem characterizes the extremal oscillations of GFBM over analytic sets in terms of their packing and Minkowski dimensions.

\begin{theorem}\label{thm:fast-set-oscillations} 
Assume that \eqref{eq:working-range} holds.
Let $0<a<b<\infty$. For every nonempty analytic set
$E\subset[a,b]$, almost surely,
\begin{equation}\label{eq:fast-packing}
\sup_{t\in E}\limsup_{h\downarrow0}
\frac{t^{\gamma/2}|X(t+h)-X(t)|}
{h^{\alpha+1/2}\sqrt{2\log(1/h)}}
=c_{1,1}\sqrt{\dim_P E},
\end{equation}
\begin{equation}\label{eq:fast-upper-minkowski}
\limsup_{h\downarrow0}\sup_{t\in E}
\frac{t^{\gamma/2}|X(t+h)-X(t)|}
{h^{\alpha+1/2}\sqrt{2\log(1/h)}}
=c_{1,1}\sqrt{\overline{\dim}_M E},
\end{equation}
and
\begin{equation}\label{eq:fast-lower-minkowski}
\liminf_{h\downarrow0}\sup_{t\in E}
\frac{t^{\gamma/2}|X(t+h)-X(t)|}
{h^{\alpha+1/2}\sqrt{2\log(1/h)}}
=c_{1,1}\sqrt{\underline{\dim}_M E}.
\end{equation}
\end{theorem}
 
 \begin{proof}
By \eqref{eq:oscillation-transfer},    
\begin{equation}\label{eq:fast-pathwise-identity}
\lim_{h\downarrow0} \sup_{t\in [a,b]}\left|
\frac{t^{\gamma/2}|X(t+h)-X(t)|}
{h^{\alpha+1/2}\sqrt{2\log(1/h)}}-\frac{|Y(t+h)-Y(t)|}
{h^{\alpha+1/2}\sqrt{2\log(1/h)}}\right|
=0, \ \ \ \text{a.s.}
\end{equation}  
The three oscillation identities for $Y$ follow from
\citet[Theorem~5.3]{KPX2000}, applied to the standard
fBm $Y/c_{1,1}$, together with stationary increments
and self-similarity.   
By the preceding uniform convergence, these identities
transfer directly to $X$, yielding
\eqref{eq:fast-packing}--\eqref{eq:fast-lower-minkowski}.
\end{proof}

  We now turn to slow points, whose study dates back to
\citet{Kahane1976,Kahane1983}.
For fBm, their existence was established by
\citet{EL2022}.
More recently, \citet{KL2026fbm} obtained oscillation
bounds over compact sets and characterized the Hausdorff
dimension spectrum of slow points using boundary-crossing
probabilities and localization techniques.

Let $\lambda:(0,\infty)\to(0,\infty)$ denote the
boundary-crossing function associated with standard fBm
with Hurst index $\alpha+1/2$, as defined in \citet[Eq. (1.1)]{KL2026fbm}.
The function $\lambda$ is continuous and strictly
decreasing, with
\[
\lim_{\theta\downarrow0}\lambda(\theta)=\infty,
\qquad
\lim_{\theta\to\infty}\lambda(\theta)=0.
\]
Accordingly, $\lambda^{-1}$ is well-defined on
$(0,\infty)$. We extend it to zero by setting
$\lambda^{-1}(0)=\infty$.

The following theorem establishes the corresponding
oscillation bounds for GFBM over compact sets.

 \begin{theorem}\label{thm:main}
Assume that \eqref{eq:working-range} holds.
For every fixed nonempty compact set
$K\subset(0,\infty)$, almost surely,
\begin{equation}\label{eq:main-bounds}
c_{1,1}\lambda^{-1}\left(\overline{\dim}_{M} K\right)
\leq
\inf_{t\in K}\limsup_{h\downarrow0}
\frac{t^{\gamma/2}|X(t+h)-X(t)|}
{h^{\alpha+1/2}}
\leq
c_{1,1}\lambda^{-1}(\dim_H K).
\end{equation}
\end{theorem}

\begin{proof} By
\eqref{eq:oscillation-transfer},
\begin{equation}\label{eq:slow-pathwise-identity}
\limsup_{h\downarrow0}
\frac{t^{\gamma/2}|X(t+h)-X(t)|}
{h^{\alpha+1/2}}
=
\limsup_{h\downarrow0}
\frac{|Y(t+h)-Y(t)|}
{h^{\alpha+1/2}}  
\qquad \text{for all } t\in K, \ \ \text{a.s.}
\end{equation} 
The assertion now follows directly from
\citet[Theorem~1.1]{KL2026fbm}, applied to the standard
fBm $Y/c_{1,1}$.
\end{proof}

 The pathwise oscillation identities established above
allow us to transfer the known fractal properties of
fBm to $X$.
The following corollary gives the Hausdorff dimension
spectrum and hitting probabilities of the fast-point set.

\begin{corollary}\label{cor:fast-points} 
Assume that \eqref{eq:working-range} holds.
\begin{itemize}
    \item[(i)]
For every fixed nonempty  compact interval
$K\subset(0,\infty)$ and every fixed $\theta\in(0,1)$,
\begin{equation}\label{eq:fast-spectrum}
\dim_H\bigl(
\mathfrak F_X(\theta)\cap K
\bigr)
=1-\theta^2
\qquad\text{a.s.}
\end{equation}
Moreover, almost surely,
$\mathfrak F_X(\theta)=\varnothing$
for all $\theta>1$.

 \item[(ii)] 
Let $E\subset[a,b]$ be a nonempty analytic set,
where $0<a<b<\infty$.
For every $\theta>0$,
\begin{equation}\label{eq:fast-hitting}
\Pbb\{
\mathfrak F_X(\theta)\cap E
\ne\varnothing
\}
=
\begin{cases}
1,&\theta^2<\dim_P E,\\
0,&\theta^2>\dim_P E.
\end{cases}
\end{equation}
\end{itemize}
\end{corollary}

\begin{proof}
By \citet[Theorem~1.4]{KS2000}, the Hausdorff
dimension of the fast-point set of standard fBm with
Hurst index $\alpha+1/2$ is $1-\theta^2$ for
$\theta\in(0,1)$. By stationary increments and
self-similarity, this result holds on every fixed
nonempty compact interval $K$.
The  identity \eqref{eq:fast-pathwise-identity}
then transfers the dimension formula to $X$,
proving \eqref{eq:fast-spectrum}.

To prove the almost-sure emptiness for $\theta>1$,
apply \eqref{eq:fast-packing} to $E=[1/n,n]$,
$n\ge2$, and take a countable intersection of the
resulting probability-one events. Since
$\dim_P[1/n,n]=1$, we obtain, almost surely,
\[
\limsup_{h\downarrow0}
\frac{t^{\gamma/2}|X(t+h)-X(t)|}
{h^{\alpha+1/2}\sqrt{2\log(1/h)}}
\le c_{1,1},
\qquad t>0.
\]
This implies that
$\mathfrak F_X(\theta)=\varnothing$
simultaneously for all $\theta>1$.

Finally, applying \eqref{eq:fast-packing} to the
fixed analytic set $E$ gives
\[
\sup_{t\in E}
\limsup_{h\downarrow0}
\frac{t^{\gamma/2}|X(t+h)-X(t)|}
{h^{\alpha+1/2}\sqrt{2\log(1/h)}}
=c_{1,1}\sqrt{\dim_P E}
\qquad\text{a.s.}
\]
If $\theta^2<\dim_P E$, the right-hand side is
strictly larger than $c_{1,1}\theta$, so there
exists $t\in E$ such that
$t\in\mathfrak F_X(\theta)$.
Conversely, if $\theta^2>\dim_P E$, the right-hand
side is strictly smaller than $c_{1,1}\theta$,
which implies that
$\mathfrak F_X(\theta)\cap E=\varnothing$.
This proves \eqref{eq:fast-hitting}.
\end{proof}

 \begin{corollary}\label{cor:slow-points} 
Assume that \eqref{eq:working-range} holds.
 \begin{itemize}
     \item[(i)] For every fixed $\theta>0$,
\begin{equation}\label{eq:spectrum}
\dim_H\Sslow(\theta)
=1-\lambda(\theta)
\qquad\text{a.s.}
\end{equation} 
As in \citet{KL2026fbm}, $\Sslow(\theta)=\emptyset$ if $\lambda(\theta)>1$.

     \item[(ii)]
Let $K\subset(0,\infty)$ be a nonempty compact set.
For every fixed $\theta>0$,
\begin{equation}\label{eq:slow-hitting}
\Pbb\{
\Sslow(\theta)\cap K
\ne\varnothing
\}
=
\begin{cases}
1,&\dim_H K>\lambda(\theta),\\
0,&\overline{\dim}_M K<\lambda(\theta).
\end{cases}
\end{equation}
\end{itemize}
\end{corollary}

\begin{proof}
Assertion~\textup{(i)} follows from
\eqref{eq:slow-pathwise-identity} and
\citet[Corollary~1.2]{KL2026fbm}.
Assertion~\textup{(ii)} follows directly from
Theorem~\ref{thm:main} and the strict monotonicity
of $\lambda^{-1}$.
\end{proof}

\subsection{The exact Hausdorff measure for the graph of GFBM}
\label{subsec:graph-hausdorff} 

The exact Hausdorff measure of the graph of
fractional Brownian motion was determined by
\cite{Xiao1997}.
For related results on general Gaussian processes, see
  \citet[Section~6]{Xiao2009}.
We use the smooth decomposition in
Proposition~\ref{prop:smooth-coupling}
to establish the corresponding result for the graph of GFBM.

For a process $U$ and an interval $I$, we write
\[
\operatorname{Gr}_U(I)
:=\{(t,U(t)):t\in I\}
\]
for the graph of $U$ over $I$.
Define the gauge function
\begin{equation}\label{eq:graph-gauge}
\varphi(r)
:=r^{\frac32-\alpha}
\left(\log\log\frac1r\right)^{\alpha+\frac12},
\qquad 0<r<e^{-e},
\end{equation}
and let $\mathcal H^\varphi$ denote the associated
Hausdorff measure.

\begin{theorem}\label{thm:graph-exact-gauge}
Assume that \eqref{eq:working-range} holds.
For every fixed $0<a<b<\infty$, almost surely,
\begin{equation}\label{eq:gfbm-graph-gauge}
0<\mathcal H^\varphi
\bigl(\operatorname{Gr}_X([a,b])\bigr)<\infty.
\end{equation}
\end{theorem}

\begin{proof}
Fix $0<a<b<\infty$.
We first observe that
\begin{equation}\label{eq:graph-gauge-scaling}
\lim_{r\downarrow0}
\frac{\varphi(cr)}{\varphi(r)}
=c^{3/2-\alpha},
\qquad c>0.
\end{equation}
Thus bi-Lipschitz maps preserve the positivity and
finiteness of $\mathcal H^\varphi$.

Since $Y/c_{1,1}$ is a standard fBm with Hurst index
$\alpha+\frac12$,
\citet[Theorem~3.1]{Xiao1997}  implies that 
\[
0<\mathcal H^\varphi
\bigl(\operatorname{Gr}_Y([0,1])\bigr)<\infty
\qquad\text{a.s.}
\]
By the stationary increments and self-similarity of $Y$,
\[
\operatorname{Gr}_{Y-Y(a)}([a,b])
\overset{d}=
T\bigl(\operatorname{Gr}_Y([0,1])\bigr),
\]
where
\[
T(u,y):=
\left(a+(b-a)u,\,
(b-a)^{\alpha+\frac12}y\right).
\]
Since $T$ is bi-Lipschitz, the preceding observation
and translation invariance give
\begin{equation}\label{eq:fbm-graph-gauge-interval}
0<\mathcal H^\varphi
\bigl(\operatorname{Gr}_Y([a,b])\bigr)<\infty
\qquad\text{a.s.}
\end{equation}

To transfer this result to $X$, define
\[
\Phi(t,y):=
\left(t,t^{-\gamma/2}y+Z(t)\right),
\]
whose inverse is
\[
\Phi^{-1}(t,x)=
\left(t,t^{\gamma/2}(x-Z(t))\right).
\]
By \eqref{eq:smooth-decomposition},
\[
\Phi\bigl(\operatorname{Gr}_Y([a,b])\bigr)
=\operatorname{Gr}_X([a,b]).
\]
Almost surely, $Z\in C^1([a,b])$, so both $\Phi$
and $\Phi^{-1}$ have bounded first derivatives on
bounded rectangles with time coordinate in $[a,b]$.
Since $X$ and $Y$ are continuous, their graphs over
$[a,b]$ are bounded.
Hence $\Phi$ restricts to an almost surely
bi-Lipschitz map between the two graphs.

Combining \eqref{eq:graph-gauge-scaling} with
\eqref{eq:fbm-graph-gauge-interval} therefore yields
\eqref{eq:gfbm-graph-gauge}.
\end{proof}

\begin{corollary}\label{cor:graph-dimension}
Assume that \eqref{eq:working-range} holds.
For every fixed $0\le a<b<\infty$, almost surely,
\begin{equation}\label{eq:gfbm-graph-dimension}
\dim_H\operatorname{Gr}_X([a,b])
=\frac32-\alpha.
\end{equation}
\end{corollary}

\begin{proof}
For $a>0$, the assertion follows from
Theorem~\ref{thm:graph-exact-gauge} and
$\varphi(r)=r^{3/2-\alpha+o(1)}$ as $r\downarrow0$.

For $a=0$, let
\[
I_n:=[2^{-n-1}b,2^{-n}b],
\qquad n\ge0.
\]
Applying the preceding case to each $I_n$ and taking
a countable intersection of probability-one events,
we obtain, almost surely,
\[
\dim_H\operatorname{Gr}_X(I_n)
=\frac32-\alpha,
\qquad n\ge0.
\]
Since $X(0)=0$,
\[
\operatorname{Gr}_X([0,b])
=\{(0,0)\}\cup
\bigcup_{n=0}^{\infty}\operatorname{Gr}_X(I_n).
\]
The assertion now follows from the countable stability
of Hausdorff dimension.
\end{proof}

\end{document}